\documentclass{amsart}

\usepackage{amssymb, amscd, graphicx, amsmath, setspace, color, enumerate, tikz-cd}
\usepackage[all]{xy}

\newtheorem{theorem}{Theorem}[section]

\newtheorem{corollary}[theorem]{Corollary}

\newtheorem{lemma}[theorem]{Lemma}

\newtheorem{proposition}[theorem]{Proposition}

\theoremstyle{remark}
\newtheorem{definition}[theorem]{Definition}

\newtheorem{remark}[theorem]{Remark}

\newcommand{\CA}{\mathcal{A}}

\newcommand{\CC}{\mathcal{C}}

\newcommand{\CS}{\mathcal{S}}
\newcommand{\CT}{\mathcal{T}}

\newcommand{\CX}{\mathcal{X}}

\newcommand{\Hom}{\mathrm{Hom}}
\newcommand{\Ima}{\mathrm{Im}}

\newcommand{\colim}{\mathrm{colim}}

\newcommand{\End}{\mathrm{End}}

\newcommand{\fp}{\mathrm{fp}}

\newcommand{\Add}{\mathrm{ Add}}

\newcommand{\Prod}{\mathrm{ Prod}}

\newcommand{\Modr}{\mathrm{ Mod}\text{-}}

\newcommand{\Ab}{\text{\bf Ab}}

\usepackage{hyperref}

\title[]{When are subgroups of finite definition finitely generated}

\author{Cristian Rafiliu}
\thanks{}

\address{"Babe\c s-Bolyai" University, Faculty of Mathematics and Computer Science, Str. Mihail Kog\u alniceanu 1, 400084, Cluj-Napoca, Romania}

\email[Cristian Rafiliu]{cristian.rafiliu@ubbcluj.ro}

\begin{document}
	
	\begin{abstract}
		In a compactly generated triangulated category, we will prove that an object is product-complete if and only if it is $\Sigma$-pure-injective and all subgroups of finite definition are finitely generated submodules. For this, we first prove a characterization for product-rigid objects. Finally, we will see that every endofinite object is product-complete.
	\end{abstract}
	
	\subjclass[2020]{Primary: 18G80, 18G05; Secondary: 16D90, 18E45.}
	
	\keywords{Compactly generated triangulated categories, subgroups of finite definition, $\Sigma$-pure-injective objects, product-complete objects, product-rigid objects}
	\maketitle
	
%\tableofcontents

\section*{Introduction}

    The subgroups of finite definition represent an important tool in studying some classes of objects. For instance, in a locally finitely presented additive category, and in particular in a category of modules, an object is $\Sigma$-pure-injective if and only if it satisfies the descending chain condition on subgroups of finite definition; see \cite[Theorem 12.3.4]{Krause2022}. An analogous result holds for compactly generated triangulated categories; see \cite[Theorem 1.1]{Bennett-Tennenhaus2023}, where subgroups of finite definition are called $pp$-definable subgroups.

    Let $M$ be an object and $X$ a compact object in a compactly generated triangulated category $\CT$. We investigate the relationship between finitely generated $\End_\CT(M)$-submodules of $\Hom_\CT(X,M)$ and subgroups of finite definition of $\Hom_\CT(X,M)$.
    
    In a locally finitely presented additive category $\CA$, if $M$ is a $\Sigma$-pure-injective object, then for every finitely presented object $X$, every finitely generated $\End_\CA(M)$-submodule of $\Hom_\CA(X,M)$ is a subgroup of finite definition; see \cite[Lemma 12.3.5]{Krause2022}. An analogous statement holds for compactly generated triangulated categories; see Lemma \ref{Lemma:SubgroupsFiniteDefinition}.

    For modules, Krause and Saor\'\i{}n proved in \cite[Proposition 4.2]{Krause&Saorin1998} that an object $M$ is product-complete if and only if it is $\Sigma$-pure-injective and every subgroup of finite definition is a finitely generated left $\End(M)$-module. We will prove this for compactly generated triangulated categories; see Theorem \ref{Theorem:ProductComplete}. To this end, we first obtain a characterization of product-rigid objects, stated in Proposition \ref{Proposition:ProductRigid}, analogous to the corresponding result for modules proved by Angeleri H\"{u}gel in \cite[Corollary 3.1]{Angeleri2002}.

    As a further consequence, we prove that every endofinite object is product-complete. Also, within the class of endonoetherian objects, we will see that the notions of endofinite, product-complete, $\Sigma$-pure-injective and endoperfect objects coincide.

\section{Preliminaries}

\subsection{Purity in locally finitely presented additive categories}

    Let $\CA$ be an additive cocomplete category. An object $X\in \CA$ is said to be \textit{finitely presented} if for every filtered colimit $\colim_{i\in I} M_i$ in $\CA$, the canonical morphism
        $$\colim_{i\in I}\Hom_\CA(X,M_i)\to \Hom_\CA(X,\colim_{i\in I} M_i)$$
    is an isomorphism. We denote by $\fp\CA$ the full subcategory of finitely presented objects in $\CA$.
    
    Recall that an additive category $\CA$ is called \textit{locally finitely presented} if it is cocomplete, $\fp\CA$ is essentially small (the isomorphism classes of objects form a set) and every object in $\CA$ is a filtered colimit of finitely presented objects. As shown in \cite[Example 1.12]{Adamek&Rosicky1994}, an important example of such a category is $\Modr\CS$, the category of all (contravariant) functors $\CS^{op}\to \Ab$, where $\CS$ is an essentially small additive category and $\Ab$ denotes the category of abelian groups.
    
    Let $\CA$ be a locally finitely presented additive category. Following \cite{Adamek&Rosicky1994}, a morphism $f:A\to B$ in $\CA$ is a \textit{pure monomorphism} if, for every morphism $b:X\to Y$ in $\fp\CA$ and every solid commutative diagram 
    	$$\begin{tikzcd}
            X \arrow[r, "b"] \arrow[d, "x"'] & Y \arrow[d, "y"] \arrow[ld, "u", dashed] \\ A \arrow[r, "f"']  & B
        \end{tikzcd},$$
    there exists a morphism $u:Y\to A$ such that $ub = x$. An object $M\in \CA$ is called \textit{pure-injective} if every pure monomorphism $M\to B$ is a split monomorphism. It is called \textit{$\Sigma$-pure-injective} if, for every set $I$, the coproduct $M^{(I)} = \bigoplus_{i\in I} M$ is pure-injective.

    \smallskip

    Let $M$ be an object and $b:X\to Y$ a morphism in $\CA$. We denote by $\Hom(Y,M)b$ the image $\Ima(\Hom_\CA(b,M))$. As in \cite[Section 12.3]{Krause2022}, if $b:X\to Y$ belongs to $\fp\CA$, the set $\Hom(Y,M)b$ is called a \textit{subgroup of finite definition of $\Hom_\CA(X,M)$}.

    For an object $C$ in an additive category $\CC$, we denote by $C/\CC$ the coslice category relative to $C$. Its objects are the morphisms in $\CC$ with domain $C$, and its morphisms are commutative triangles between these morphisms. The following lemma is a key step in the proof of Lemma \ref{Lemma:SubgroupsOfFiniteDefinition} and represents the reason why we consider locally finitely presented additive categories.
    
    \begin{lemma}
        \label{Lemma:Stationary}
        Let $M$ be a $\Sigma$-pure-injective object in a locally finitely presented additive category $\CA$, and let $b:X\to Y$ be a morphism in $\CA$ with $X\in \fp\CA$.
        
        If $b:X\to Y$ is the filtered colimit (in $X/\CA$) of a family $(b_i:X\to Y_i)_{i\in I}$ of morphisms in $\fp\CA$, then there exists $k_0\in I$ such that $\Hom(Y,M)b = \Hom(Y_{k_0},M)b_{k_0}$.
    \end{lemma}
    
    \begin{proof}
        For any morphism $i\to j$ in $I$, the following inclusions hold:
            $$\Hom(Y_i,M)b_i\supseteq \Hom(Y_j,M)b_j\supseteq \Hom(Y,M)b.$$
        
        The family $\{\Hom(Y_i,M)b_i\}_{i\in I}$ is a filtered descending family of subgroups of finite definition of $\Hom_\CA(X,M)$, each of which contains $\Hom(Y,M)b$. However, since $M$ is a $\Sigma$-pure-injective object, according to \cite[Theorem 12.3.4]{Krause2022}, we have descending chain condition on subgroups of finite definition of $\Hom_\CA(X,M)$, so the family has a minimal element. Therefore, there exists $k_0\in I$ such that $\Hom(Y_i,M)b_i = \Hom(Y_{k_0},M)b_{k_0}$ for all $i\in I$ such that there exists a morphism $k_0\to i$ in $I$.
    
        We have $\Hom(Y,M)b\subseteq \Hom(Y_{k_0},M)b_{k_0}$.
        \smallskip
        
        We will prove the converse inclusion. Take an element $h \in \Hom(Y_{k_0},M)b_{k_0}$. For any $i\in I$ such that there exists a morphism $k_0\to i$ in $I$, the morphism $h$ belongs to $\Hom(Y_i,M)b_i$, so it is of the form $h = f_ib_i$, for some $f_i:Y_i\to M$.
    
        For any $k_0\to i\in I$, we consider $P_i$ the pushout of $b_i:X\to Y_i$ and $h:X\to M$,
            $$\begin{tikzcd}
    			X & Y_i \\
    			M & P_i \\
    			& & M
    			\arrow["b_i", from=1-1, to=1-2]
    			\arrow["h"', from=1-1, to=2-1]
    			\arrow["{y_i}", from=1-2, to=2-2]
    			\arrow["{s_i}"', from=2-1, to=2-2]
    			\arrow["{f_i}", bend left, from=1-2, to=3-3]
    			\arrow["{1_M}"', bend right, from=2-1, to=3-3]
    			\arrow["r_i", dashed, from=2-2, to=3-3]
                \arrow["\lrcorner"{anchor=center, pos=0.125, rotate=180}, draw=none, from=2-2, to=1-1]
            \end{tikzcd}$$
            
        Remark that $s_i$ is a split monomorphism. Indeed, since $f_ib_i = 1_M h$, it follows that there exists a unique morphism $r_i:P_i\to M$ such that $r_iy_i = f_i$ and $r_is_i = 1_M$.
    
        Also, we take the pushout of $b$ and $h$,
        $$\begin{tikzcd}
            X \arrow[r, "b"] \arrow[d, "h"'] & Y \arrow[d, "y"] \\
            M \arrow[r, "s"']                & P     
            \arrow["\lrcorner"{anchor=center, pos=0.125, rotate=180}, draw=none, from=2-2, to=1-1]
        \end{tikzcd}$$

        Since $I$ is a filtered category, the coslice category $k_0/I$ is also filtered. Moreover, $k_0/I$ is cofinal in $I$, meaning $\colim_{k_0\to i}Y_i \cong Y$.
        
        Because pushouts commute with filtered colimits in every cocomplete category, it follows that $s:M\to P$ is the filtered colimit of $s_i:M\to P_i$ ($k_0\to i\in I$) and $y:Y\to P$ is the filtered colimit of $y_i:Y_i\to P_i$ ($k_0\to i\in I$).
    
        Since $s:M\to P$ is a filtered colimit of split monomorphisms, according to \cite[Proposition 2.30.(i)]{Adamek&Rosicky1994}, it is a pure monomorphism. However, $M$ is pure-injective, so $s$ is a split monomorphism. Let $r:P\to M$ be a morphism such that $rs = 1_M$.
    
        If we define the map $f:Y\to M$ as $f = ry$, it follows that $h = fb$, so $h$ belongs to $\Hom(Y,M)b$. Indeed, $fb = ryb = rsh = h$.
    \end{proof}

    \begin{corollary}
    \label{Corollary:HsubgroupsLFP}
        Let $M$ be a $\Sigma$-pure-injective object in a locally finitely presented additive category $\CA$, and let $b:X\to Y$ be a morphism in $\CA$ with $X\in \fp\CA$.
        
        Then there exists a morphism $c:X\to Z$ in $\fp\CA$ and a morphism $y:Z\to Y$ such that $b = yc$ and $\Hom(Y,M)b = \Hom(Z,M)c$.
    \end{corollary}

    \begin{proof}
        The conclusion follows directly from Lemma \ref{Lemma:Stationary}. Indeed, by \cite[Remark 11.1.3]{Krause2022}, $b:X\to Y$ is the filtered colimit (in $X/\CA$) of a family $(b_i:X\to Y_i)_{i\in I}$ of morphisms in $\fp\CA$. Denote by $y_i:Y_i\to Y$ the colimit morphisms (in $X/\CA$), so that $y_ib_i = b$ for all $i$. By Lemma \ref{Lemma:Stationary} there exists $k_0\in I$ with $\Hom(Y,M)b = \Hom(Y_{k_0},M)b_{k_0}$. Take $c = b_{k_0}$ and $y = y_{k_0}$.
    \end{proof}

\subsection{Compactly generated triangulated categories}

    We assume that the notion of triangulated category is known, and we refer to the book by Neeman \cite{Neeman2001} for more information. In what follows, we recall only the notion of a compactly generated triangulated category, as in \cite{Krause2000}.
    
    Let $\CT$ be a triangulated category with arbitrary coproducts. An object $X$ in $\CT$ is called \textit{compact} if for every family $(M_i)_{i\in I}$ of objects in $\CT$, any morphism $f:X\to \bigoplus_{i\in I}M_i$ factorizes canonically through $\bigoplus_{i\in J}M_i$, for some finite subset $J\subseteq I$. This means that there exists a morphism $\overline{f}:X\to \bigoplus_{i\in J} M_i$ such that the following diagram commutes:
	    $$\begin{tikzcd}
			X \arrow[rr, "f"] \arrow[rd, "\overline{f}"', dashed] &                                                    & \bigoplus_{i\in I} M_i \\
			& \bigoplus_{i\in J} M_i \arrow[ru, "u_{J,I}"', hook] &                       
		\end{tikzcd},$$
    where $u_{J,I}:\bigoplus_{i\in J} M_i\to \bigoplus_{i\in I} M_i$ denotes the canonical injection.
    \smallskip
    
    We denote by $\CT^c$ the full subcategory of compact objects in $\CT$, which is a triangulated subcategory (see \cite[Lemma 4.1.4]{Neeman2001}), and assume that it is essentially small. If, in addition, for each nonzero object $M\in \CT$, we have $\Hom_\CT(\CT^c,M)\neq 0$, then $\CT$ is called a \textit{compactly generated triangulated category}.
    
    \textit{From now on, throughout the paper, we will assume that $\CT$ is a compactly generated triangulated category.} We mention that $\CT$ also has arbitrary products, see \cite[Lemma 1.5]{Krause2000}, and it is an idempotent complete category, see \cite[Proposition 1.6.8]{Neeman2001}.

\subsection{Purity in compactly generated triangulated categories}

    Similarly to the case of locally finitely presented additive categories, we recall some definitions in the context of compactly generated triangulated categories. Introduced by Krause \cite{Krause2000}, a morphism $f:A\to B$ in $\CT$ is called a \textit{pure monomorphism} if, for every $X\in \CT^c$, the morphism $\Hom_\CT(X,f)$ is injective. It is worth noting that a somewhat striking phenomenon occurs in triangulated categories: every monomorphism is necessarily a split monomorphism. Consequently, every monomorphism in $\CT$ is a pure monomorphism.

    An important tool for studying some properties in a compactly generated triangulated category $\CT$ is \textit{the restricted Yoneda functor}
        $$H:\CT\to \Modr\CT^c, M\mapsto H_M := \Hom_\CT(-,M)|_{\CT^c},$$
    considered for the first time by Krause \cite{Krause2000}. We recall that $\Modr\CT^c$ denotes the category of all (contravariant) functors of the form $(\CT^c)^{op}\to \Ab$ and is a locally finitely presented Grothendieck category. The following lemmas will be useful.

    \begin{lemma}
        \label{Lemma:Compacte}
        \cite[Proposition 1.4]{Prest&Wagstaffe2024}
        Let $X\in \CT^c$ be a compact object. Then, for every $M\in \CT$, the canonical map induced by the restricted Yoneda functor $\Hom_\CT(X,M)\to \Hom_{\Modr\CT^c}(H_X,H_M)$ is an isomorphism.
    \end{lemma}
    
    An object $M\in \CT$ is called \textit{pure-injective} if every pure monomorphism of the form $M\to B$ is a split monomorphism.

    \begin{lemma}\cite[Theorem 1.8]{Krause2000}
        \label{Lemma:Pure-injective}
        Let $M$ be an object in $\CT$. Then $M$ is pure-injective if and only if, for every $Y\in \CT$, the canonical map induced by the restricted Yoneda functor $\Hom_\CT(Y,M)\to \Hom_{\Modr\CT^c}(H_Y,H_M)$ is an isomorphism.
    \end{lemma}
    
    An object $M$ in $\CT$ is called \textit{$\Sigma$-pure-injective} if, for every set $I$, the coproduct $M^{(I)} = \bigoplus_{i\in I} M$ is pure-injective. According to \cite[Theorem 1.8]{Krause2000} and \cite[p. 153]{Prest&Wagstaffe2024}, an object $M$ in $\CT$ is pure-injective if and only if $H_M$ is pure-injective in $\Modr\CT^c$. As a direct consequence, since the functor $H$ commutes with arbitrary coproducts, we obtain the following lemma.

    \begin{lemma}
        \label{Lemma:SigmaPureInjectivity}
        An object $M$ of $\CT$ is $\Sigma$-pure-injective if and only if $H_M$ is a $\Sigma$-pure-injective object in $\Modr\CT^c$.
    \end{lemma}

\section{Subgroups of finite definition in $\CT$}
    
    Following \cite{Garkusha&Prest2005}, we introduce the notion of subgroups of finite definition in a compactly generated triangulated category $\CT$. We also introduce the notion of $H$-subgroups, following \cite[Definition 2.1]{Angeleri&Herbera2008}.

    \begin{definition}
        Let $M$ be an object and $b:X\to Y$ a morphism in $\CT$. We denote by $\Hom(Y,M)b$ the image of the map $\Hom_\CT(b,M)$ and it is called an \textit{$H$-subgroup of $\Hom_\CT(X,M)$}. If $b:X\to Y\in \CT^c$, then $\Hom(Y,M)b$ is called a \textit{subgroup of finite definition of $\Hom_\CT(X,M)$}.
    \end{definition}

    \begin{remark}
        For any $M\in \CT$ and any morphism $b:X\to Y$, the $H$-subgroup $\Hom(Y,M)b$ is a left $\End_\CT(M)$-submodule of $\Hom_\CT(X,M)$.
    \end{remark}

    The following result was proved in \cite[Lemma 5.5]{Krause2023} or \cite[Lemma 4.8]{Krause&Reichenbach2001} and could also be obtained as a consequence of \cite[Proposition 3.1]{Garkusha&Prest2005}.

    \begin{lemma}\cite[Lemma 5.5]{Krause2023}
        \label{Lemma:Lattice}
        Let $M\in \CT$ and $X\in \CT^c$. Then:
        \begin{enumerate}
            \item[1)] The intersection of two subgroups of finite definition of $\Hom_\CT(X,M)$ is a subgroup of finite definition of $\Hom_\CT(X,M)$.
            
            \item[2)] The sum of two subgroups of finite definition of $\Hom_\CT(X,M)$ is a subgroup of finite definition of $\Hom_\CT(X,M)$.
        \end{enumerate}
    \end{lemma}

    As mentioned in the introduction, the following proposition shows the important role played by subgroups of finite definition in the characterization of $\Sigma$-pure-injective objects. For an object $M\in \CT$ and a set $I$, we denote by $M^I := \prod_{i\in I} M$ and by $M^{(I)} := \bigoplus_{i\in I} M$.

    \begin{proposition}
        \cite[Theorem 1.1]{Bennett-Tennenhaus2023}
    	\label{Proposition:Bennett-Tennenhaus}
    	For an object $M$ in $\CT$ the following are equivalent:
    	\begin{enumerate}
    		\item[(i)] $M$ is $\Sigma$-pure-injective.
    		\item[(ii)]  For any set $I$, the canonical morphism $u:M^{(I)}\to M^I$ is a split monomorphism.
    		\item[(iii)] For any object $X$ of $\CT^c$, every descending chain of subgroups of finite definition of $\Hom_\CT(X,M)$ is stationary.
    	\end{enumerate}
    \end{proposition}

    Let $M\in \CT$ and $X\in \CT^c$. The notions of $H$-subgroups and subgroups of finite definition of $\Hom_\CT(X,M)$ are analogous to the so-called matrix subgroups and finite matrix subgroups from module theory. If $M$ is a $\Sigma$-pure-injective module, then all matrix subgroups are finite matrix subgroups, see \cite[p. 704]{Zimmermann-Huisgen&Zimmermann1990}. We now establish that this is also true for compactly generated triangulated categories.

    \begin{lemma}
        \label{Lemma:SubgroupsOfFiniteDefinition}
        Let $b:X\to Y$ be a morphism in $\CT$ with $X\in \CT^c$. If $M$ is a $\Sigma$-pure-injective object in $\CT$, then there exist a morphism $c:X\to Z$ in $\CT^c$ and a morphism $y:Z\to Y$ such that $b = yc$ and $\Hom(Y,M)b = \Hom(Z,M)c$.
    \end{lemma}

    \begin{proof}
        By Lemma \ref{Lemma:SigmaPureInjectivity}, the object $H_M$ is $\Sigma$-pure-injective. Applying Corollary \ref{Corollary:HsubgroupsLFP} to the morphism $H_b:H_X\to H_Y$ we obtain a finitely presented object $Z'$ together with morphisms $c':H_X\to Z'$ and $y':Z'\to H_Y$ such that $H_b = y'c'$ and $\Hom(H_Y,H_M)H_b = \Hom(Z',H_M)c'$.

        According to \cite[Theorem 16.1.2 and Proposition 10.1.13]{Prest2009}, the object $H_Y$ is flat, and the morphism $y'$ factorizes through a representable functor $H_Z$, where $Z$ is a compact object. More precisely, there exist morphisms $p:Z'\to H_Z$ and $q:H_Z\to H_Y$ such that $qp = y'$.
            $$\begin{tikzcd}
                H_X \arrow[rrrr, "H_b"] \arrow[rd, "c'"'] & & &  & H_Y \\ & Z' \arrow[rrru, "y'"'] \arrow[rd, "p"'] & &  & \\ & & H_Z \arrow[rruu, "q"'] &  &
            \end{tikzcd}$$
            
        By Lemma \ref{Lemma:Compacte}, $pc'=H_c$ and $q = H_y$ for some morphisms $c:X\to Z$ and $y:Z\to Y$. Consequently, $H_b = H_{yc}$. Applying Lemma \ref{Lemma:Compacte} once more, we obtain $b = yc$. It follows that $\Hom(Y,M)b\subseteq \Hom(Z,M)c$.

        Conversely, let $f = gc$, where $g:Z\to M$. Then $H_f = H_gH_c = H_g p c'\in \Hom(Z',H_M)c'$. It follows that $H_f$ belongs to $\Hom(H_Y,H_M)H_b$. Thus, $H_f = \overline{\varphi}H_b$, for some $\overline{\varphi}:H_Y\to H_M$. Because $M$ is pure-injective, Lemma \ref{Lemma:Pure-injective} ensures the existence of a morphism $\varphi:Y\to M$ such that $\overline{\varphi} = H_\varphi$. We obtain $H_f = H_{\varphi b}$. Hence, we obtain $f = \varphi b$, which shows that $f\in \Hom(Y,M)b$.
    \end{proof}

    We now obtain the following result, which can also be derived by following the proof of \cite[Corollary 8.5]{Bennett-Tennenhaus2023}.
    
    \begin{lemma}
        \label{Lemma:SubgroupsFiniteDefinition}
        If $M$ is a $\Sigma$-pure-injective object of $\CT$ and $X\in \CT^c$ is compact, then every finitely generated $\End_\CT(M)$-submodule of $\Hom_\CT(X,M)$ is a subgroup of finite definition of $\Hom_\CT(X,M)$.
    \end{lemma}
	
	\begin{proof}
		Let $\End_\CT(M)b$ be a cyclic $\End_\CT(M)$-submodule of $\Hom_\CT(X,M)$, for some morphism $b:X\to M$ with $X\in \CT^c$. Because $\End_\CT(M)b$ is precisely the $H$-subgroup $\Hom(M,M)b$, the $\Sigma$-pure-injectivity of $M$, together with Lemma \ref{Lemma:SubgroupsOfFiniteDefinition}, implies that $\End_\CT(M)b$ is a subgroup of finite definition of $\Hom_\CT(X,M)$. Consequently, by Lemma \ref{Lemma:Lattice}, every finitely generated $\End_\CT(M)$-submodule of $\Hom_\CT(X,M)$, viewed as a finite sum of cyclic submodules, is also a subgroup of finite definition.
	\end{proof}

    We could ask when the converse happens: \textit{When is a subgroup of finite definition a finitely generated one?}
    
    Next, we will prove two lemmas: the first provides a sufficient condition, while the second provides a necessary condition. These results are adaptations of the corresponding proofs for modules, namely, Lemma 3.1 and Lemma 3.10 in \cite{Angeleri2000}, or Lemma 2.1 together with the implication $(2)\Rightarrow(3)$ in Theorem 2.2 of \cite{Angeleri2002}. Also, in the next section, we will give, under the hypothesis that $M$ is $\Sigma$-pure-injective, a necessary and sufficient condition so that the subgroups of finite definition, respectively, finitely generated $\End_\CT(M)$-submodules of $\Hom_\CT(X,M)$ coincide. For an object $M$ we denote by $\Add(M)$ the class of all direct summands in coproducts of copies of $M$.
    
    \begin{lemma}
    	\label{Lemma:SufficientCondition}
    	Let $M$ be an object of $\CT$. Suppose that there exists a morphism $a:Y\to L$, for some $L\in \Add(M)$, such that $\Hom_\CT(a,M)$ is surjective. Then, for every $X\in \CT^c$ and every morphism $b:X\to Y$, $\Hom(Y,M)b$ is a finitely generated left $\End_\CT(M)$-module.
    \end{lemma}
    
    \begin{proof}
    	Since $L\in \Add(M)$, there exists a split monomorphism $e:L\to M^{(I)}$, for some set $I$. Let $\bar{e}:M^{(I)}\to L$ be a morphism such that $\bar{e}e = 1_L$.
    	
    	Let $X\in \CT^c$ and let $b:X\to Y$ be a morphism. Since $X$ is compact, there exist a finite subset $J\subseteq I$ and a morphism $\varphi:X\to M^{(J)}$ such that the following diagram commutes:
    		$$\begin{tikzcd}
    			X \arrow[rd, "b"'] \arrow[rr, "\varphi", dashed] &                  & M^{(J)} \arrow[rd, "u_{J,I}"] &         \\
    			& Y \arrow[r, "a"] & L \arrow[r, "e"]            & M^{(I)}
    		\end{tikzcd}$$
            
    	We consider the morphism $\Hom_\CT(\varphi,M):\Hom_\CT(M^{(J)},M)\to \Hom_\CT(X,M)$ and prove that $\Ima (\Hom_\CT(\varphi,M)) = \Hom(Y,M)b$. This yields an epimorphism $\Hom_\CT(M^{(J)},M)\to \Hom_\CT(Y,M)b$, from which the desired conclusion follows.
    	
    	Let $f = g\varphi$ be a morphism in $\Ima (\Hom_\CT(\varphi,M))$, for some $g:M^{(J)}\to M$. By the universal mapping property of the coproduct $M^{(I)}$, there exists a morphism $h:M^{(I)}\to M$ such that $g = h u_{J,I}$. Consequently, from the commutative diagram above, we obtain $heab = f$. Hence, $f\in \Hom(Y,M)b$.
    	
    	Conversely, let $f = gb\in \Hom(Y,M)b$, for some $g:Y\to M$. Because $\Hom_\CT(a,M)$ is surjective, there exists $h:L\to M$ such that $ha = g$. We have $f = gb = hab = h\bar{e}eab = h\bar{e}u_{J,I}\varphi$, so $f$ belongs to $\Ima(\Hom_\CT(\varphi,M))$.
    \end{proof}
    
    \begin{lemma}
    	\label{Lemma:NecessaryCondition}
    	Let $M$ be an object in $\CT$, and let $b:X\to Y$ be a morphism in $\CT$.
    	
    	If $\Hom(Y,M)b$ is a finitely generated left $\End_\CT(M)$-module, then for every morphism $\mu:Y\to M^I$, there exist a finite set $J$ and morphisms $h:Y\to M^J$ and $\varphi:M^J\to M^I$ such that the following diagram commutes:
    	$$\begin{tikzcd}
    		X \arrow[r, "b"] \arrow[d, no head] \arrow[d, no head, shift right] & Y \arrow[r, "\mu"] & M^I \\
    		X \arrow[r, "b"'] & Y \arrow[r, dashed, "h"'] & M^J \arrow[u, dashed, "\varphi"']
    	\end{tikzcd}$$
    \end{lemma}
    
    \begin{proof}
    	Let $(f_jb)_{j\in J}$ be a generating set of $\Hom(Y,M)b$ for a finite set $J$ and some morphisms $f_j:Y\to M$.
    	
    	By the universal property of products, there exists $h:Y\to M^J$ such that, for each $j\in J$, the following diagram commutes:
    		$$\begin{tikzcd}
    			Y \arrow[d, "h"', dashed] \arrow[rd, "f_j"] &   \\
    			M^J \arrow[r, "p_j"']                     & M
    		\end{tikzcd},$$
    	where $p_j:M^J\to M$ denote the canonical projections.
    	
    	Let $i\in I$ and $\pi_i:M^I\to M$ be the canonical projection. Because $\pi_i \mu b$ belongs to $\Hom(Y,M)b$, it follows that $\pi_i \mu b = \sum_{j\in J} s_{ij}(f_jb)$, for some scalars $s_{ij}$ in $\End_\CT(M)$. We define $\varphi_i:M^J\to M$ as $\varphi_i = \sum_{j\in J} s_{ij}p_j$.

        Now, let $\varphi:M^J\to M^I$ be the product morphism induced by the family $(\varphi_i)_{i\in I}$. Thus, for every $i\in I$, the following diagram commutes:
    		$$\begin{tikzcd}
    			M^J \arrow[d, "\varphi"', dashed] \arrow[rd, "\varphi_i"] &   \\
    			M^I \arrow[r, "\pi_i"']                                   & M
    		\end{tikzcd}.$$
    	Finally, for every $i\in I$, we have $\pi_i \varphi hb = \varphi_i hb = (\sum_{j\in J} s_{ij}p_j) hb = \sum_{j\in J} (s_{ij}p_j h b) =$\\
    	$= \sum_{j\in J} (s_{ij}f_j b) = \pi_i \mu b$. Thus, $\varphi hb = \mu b$.
    \end{proof}
    
\section{Product-complete objects}

\subsection{Product-rigid objects}
    
    We begin this section by introducing product-rigid objects in compactly generated triangulated categories and proving a similar result to that in the case of modules (see \cite[Corollary 3.1]{Angeleri2002} or \cite[Theorem 4.1]{Angeleri2000}).
    
    Let $\CX$ be a class of objects in $\CT$. Recall that a morphism $a:Y\to L$ in $\CT$ is called an \textit{$\CX$-preenvelope of $Y$} if $L\in \CX$ and $\Hom_\CT(a,X)$ is surjective for each $X\in \CX$. If any object in $\CT$ has a $\CX$-preenvelope, then we will say that $\CX$ is a \textit{preenveloping class} in $\CT$.

    For an object $M\in \CT$, we denote by $\Prod(M)$ the class of all direct summands of arbitrary products of copies of $M$.
    
    \begin{proposition}
    	\label{Proposition:ProductRigid}
    	Let $Y\neq 0$ be an object in $\CT$. Consider the following properties:
    	\begin{itemize}
    		\item[(1)] $Y$ is isomorphic to a direct summand of $M$.
    		\item[(2)] $Y$ has an $\Add(M)$-preenvelope.
    		\item[(3)] For every compact object $X\in\CT^c$ and every morphism $b:X\to Y$, the $H$-subgroup $\Hom(Y,M)b$ of $\Hom_\CT(X,M)$ is a finitely generated left $\End_\CT(M)$-module.
    		\item[(4)] There exists $0\neq X\in \CT^c$ and a nonzero morphism $b:X\to Y$ such that the $H$-subgroup $\Hom(Y,M)b$ of $\Hom_\CT(X,M)$ is a finitely generated left $\End_\CT(M)$-module.
    	\end{itemize}
    	Then the implications $(1)\implies (2)\implies (3)\implies (4)$ hold. Moreover, if $Y$ is an object of $\Prod(M)$ with a local endomorphism ring, then $(4)\implies (1)$.
    \end{proposition}
    
    \begin{proof}
    	$(1)\implies (2)$ There exists a split monomorphism $a:Y\to M$, which is readily seen to be an $\Add(M)$-preenvelope of $Y$.
    	
    	$(2)\implies (3)$ There exists a morphism $a:Y\to L$, for some $L\in \Add(M)$, with $\Hom_\CT(a,M)$ surjective. So, using Lemma \ref{Lemma:SufficientCondition}, we obtain the conclusion.
    	
    	$(3)\implies (4)$ Because $\CT$ is a compactly generated triangulated category, there exists an object $X\in \CT^c$ such that $\Hom_\CT(X,Y)\neq 0$. Choosing a nonzero morphism $b\in \Hom_\CT(X,Y)$, we obtain $(4)$.
        \smallskip
    	
    	Let $Y\in \Prod(M)$ with a local endomorphism ring. We prove the implication $(4)\implies (1)$. Since $Y\in \Prod(M)$, there exist a split monomorphism $\mu:Y\to M^I$ and a split epimorphism $\varepsilon:M^I\to Y$ such that $\varepsilon\mu = 1_Y$.
    	
    	According to Lemma \ref{Lemma:NecessaryCondition}, there exist a finite set $J$ and morphisms $h:Y\to M^J$ and $\varphi:M^J\to M^I$ such that the following diagram is commutative:
    		$$\begin{tikzcd}
    			X \arrow[r, "b"] \arrow[d, no head] \arrow[d, no head, shift right] & Y \arrow[r, "\mu"] & M^I \\
    			X \arrow[r, "b"'] & Y \arrow[r, dashed, "h"'] & M^J \arrow[u, dashed, "\varphi"']
    		\end{tikzcd}.$$
    	Because $(\varepsilon \varphi h - 1_Y)b = 0$ and $b\neq 0$, it follows that $\varepsilon \varphi h - 1_Y$ is not an isomorphism.
    	
    	Let $\sigma_j:M\to M^J$ be the injections and $\pi_j:M^J\to M$ be the projections of the biproduct $M^J$ ($J$ is finite). Then $\sum_{j\in J}(\varepsilon \varphi \sigma_j \pi_j h) = \varepsilon \varphi \sum_{j\in J}(\sigma_j \pi_j) h = \varepsilon \varphi h$, so
    		$$\sum_{j\in J}(\varepsilon \varphi \sigma_j \pi_j h) + (1_Y-\varepsilon \varphi h) = 1_Y.$$
        
    	But $\End_\CT(Y)$ is a local ring and $(1_Y-\varepsilon \varphi h)$ is not an isomorphism, so there exists $j\in J$ such that $\varepsilon \varphi \sigma_j \pi_j h$ is an isomorphism. This implies that $\pi_j h: Y\to M$ is a split monomorphism. Since $\CT$ is idempotent complete, we conclude that $Y$ is isomorphic to a direct summand of $M$.
    \end{proof}

    An object $M$ is said to be \textit{product-rigid} if every object $Y\in \Prod(M)$ with a local endomorphism ring satisfies one of the equivalent conditions in the preceding proposition.
    
\subsection{A characterization of product-complete objects}
    
    Recall that an object $M$ is said to be \textit{product-complete} if it satisfies $\Prod(M)\subseteq \Add(M)$. The notion was introduced in module theory by Krause and Saor\'\i{}n \cite{Krause&Saorin1998}. We refer to \cite{Breaz&Rafiliu2025} for characterizations of product-complete objects in compactly generated triangulated categories. We recall below several properties of product-complete objects that will be useful in the sequel.
    
    \begin{lemma}
    	\label{Lemma:PropertiesProductComplete}
    	Let $M$ be a product-complete object in $\CT$. Then:
    	\begin{enumerate}
    		\item[$1)$] $M$ is $\Sigma$-pure-injective.
    		\item[$2)$] $\Add(M)$ is a preenveloping class in $\CT$.
    	\end{enumerate}
    \end{lemma}
    
\begin{proof}
	For $1)$, see \cite[Theorem 4.10]{Breaz&Rafiliu2025}.

    In additive categories with arbitrary products, classes of the form $\Prod(M)$ are preenveloping. Since $M$ is $\Sigma$-pure-injective, according to Proposition \ref{Proposition:Bennett-Tennenhaus}, the canonical morphism $M^{(I)}\to M^I$ is a split monomorphism for every set $I$. It follows that $\Add(M)\subseteq \Prod(M)$. Consequently, we obtain $\Add(M) = \Prod(M)$, and hence $\Add(M)$ is also a preenveloping class.
\end{proof}

In \cite[Theorem 4.10]{Breaz&Rafiliu2025} it was proved that an object is product-complete if and only if it is $\Sigma$-pure-injective and product-rigid. In what follows, we establish another characterization, analogous to \cite[Proposition 4.2]{Krause&Saorin1998} for module categories.

\begin{theorem}
    \label{Theorem:ProductComplete}
	Let $M$ be an object in $\CT$. The following are equivalent:
	\begin{enumerate}
		\item[(i)] $M$ is product-complete.
		
		\item[(ii)] $M$ is $\Sigma$-pure-injective, and if $X\in \CT^c$ and $D$ is an $\End_\CT(M)$-submodule of $\Hom_\CT(X,M)$ the following are equivalent:
			\begin{enumerate}
				\item[$(a)$] $D$ is finitely generated. 
				\item[$(b)$] $D$ is a subgroup of finite definition of $\Hom_\CT(X,M)$.
				\item[$(c)$] $D$ is an $H$-subgroup of $\Hom_\CT(X,M)$.
			\end{enumerate}
        \item[(iii)] $M$ is $\Sigma$-pure-injective and, for every $X\in \CT^c$, every subgroup of finite definition of $\Hom_\CT(X,M)$ is a finitely generated left $\End_\CT(M)$-module.
		
		\item[(iv)] $M$ is $\Sigma$-pure-injective and product-rigid.
	\end{enumerate}
\end{theorem}

\begin{proof}
	$(i)\implies (ii)$ From Lemma \ref{Lemma:PropertiesProductComplete}, we know that $M$ is $\Sigma$-pure-injective. 
    
    Let $X\in \CT^c$ and let $D$ be an $\End_\CT(M)$-submodule of $\Hom_\CT(X,M)$.
		The implication $(a)\implies (b)$ follows from the Lemma \ref{Lemma:SubgroupsFiniteDefinition} and the implication $(b)\implies (c)$ is trivial. Because $\Add(M)$ is a preenveloping class in $\CT$, according to Proposition \ref{Proposition:ProductRigid}, we obtain that all $H$-subgroups of $\Hom_\CT(X,M)$ are finitely generated $\End_\CT(M)$-modules, so the implication $(c)\implies (a)$ also holds.

    $(ii)\implies (iii)$ It is clear.
	
	$(iii)\implies (iv)$ Let $0\neq Y\in \Prod(M)$ be an object with local endomorphism ring. There exists $X\in \CT^c$ and a nonzero morphism $b:X\to Y$. Taking the $H$-subgroup $\Hom(Y,M)b$ of $\Hom_\CT(X,M)$, according to Lemma \ref{Lemma:SubgroupsOfFiniteDefinition}, it is also a subgroup of finite definition, so by hypothesis it is a finitely generated $\End_\CT(M)$-module. Thus, using again Proposition \ref{Proposition:ProductRigid}, it follows that $M$ is product-rigid.
	
	$(iv)\implies (i)$ See \cite[Theorem 4.10]{Breaz&Rafiliu2025}.
\end{proof}

\subsection{Endofinite objects}
    
	Following \cite{Krause&Reichenbach2001}, an object $M\in \CT$ is called \textit{endofinite} if, for every $X\in \CT^c$, the left $\End_\CT(M)$-module $\Hom_\CT(X,M)$ has finite length; equivalently, it is both Artinian and Noetherian as an $\End_\CT(M)$-module. As an immediate consequence of Theorem \ref{Theorem:ProductComplete}, we will prove that any endofinite object is product-complete. In order to simplify the exposition in this subsection, \textit{when we refer to $\Hom_\CT(X,M)$, we mean the left $\End_\CT(M)$-module $\Hom_\CT(X,M)$}. We will also use the abbreviations ACC and DCC for the ascending chain condition and descending chain condition, respectively.

\begin{lemma}
	\label{Lemma:Hom(X,M)Noetherian}
	Let $M$ be an object in $\CT$ and $X\in \CT^c$. The following are equivalent:
	\begin{enumerate}
		\item[(i)] $\Hom_\CT(X,M)$ is Noetherian.
		\item[(ii)] each submodule of $\Hom_\CT(X,M)$ is finitely generated.
	\end{enumerate}
	
	Moreover, if $M$ is $\Sigma$-pure-injective, then the above conditions are equivalent to
	\begin{enumerate}
		\item[(iii)] $\Hom_\CT(X,M)$ has ACC on subgroups of finite definition.
	\end{enumerate}
\end{lemma}

\begin{proof}
	The equivalence $(i)\iff (ii)$ is known for modules in general; see \cite[Proposition 3.1.5]{Hazewinkel&Gubareni&Kirichenko2004}.
	
	Since $(i)\implies (iii)$ is clear, it remains to prove the implication $(iii)\implies (ii)$. For this, we adapt the proof from \cite[Proposition 3.1.5]{Hazewinkel&Gubareni&Kirichenko2004}.
	
	Assume that there is a submodule $S$ of $\Hom_\CT(X,M)$ such that it is not finitely generated. Let $f_1\in S$, $f_1\neq 0$. Then $\left\langle f_1\right\rangle \neq S$, so there exists $f_2\in S\backslash \left\langle f_1\right\rangle$. Inductively, we obtain a strictly ascending chain of finitely generated submodules:
		$$\left\langle f_1\right\rangle \subsetneq \left\langle f_1, f_2 \right\rangle \subsetneq ... \subsetneq \left\langle f_1, f_2, ..., f_n \right\rangle \subsetneq ... .$$
	According to Lemma \ref{Lemma:SubgroupsFiniteDefinition}, since $M$ is $\Sigma$-pure-injective, it follows that each of these finitely generated submodules is a subgroup of finite definition. This contradicts the assumption, so we get the conclusion.
\end{proof}

We also have the following characterization of endofinite objects analogous to the one for locally finitely presented additive categories, \cite[Corollary 13.1.10]{Krause2022}.

\begin{lemma}\cite[Proposition 4.9 and Remark 4.11]{Krause&Reichenbach2001}
	\label{Lemma:Endofinite}
	An object $M$ in $\CT$ is endofinite if and only if, for any $X\in \CT^c$, the module $\Hom_\CT(X,M)$ satisfies DCC and ACC on subgroups of finite definition.
\end{lemma}

We are now ready to prove that every endofinite object in a compactly generated triangulated category $\CT$ is product-complete. For an alternative proof, under the additional assumption that $\CT$ is algebraic, one may follow the argument in \cite[Example 4.7]{Kostas&Psaroudakis&Vitoria2025}.

\begin{corollary}
	Any endofinite object is a product-complete object.
\end{corollary}

\begin{proof}
	By Lemmas \ref{Lemma:Hom(X,M)Noetherian} and  \ref{Lemma:Endofinite}, an object $M$ is endofinite if and only if it is $\Sigma$-pure-injective and, for any $X\in \CT^c$, each submodule of $\Hom_\CT(X,M)$ is finitely generated. It follows from Theorem \ref{Theorem:ProductComplete} that $M$ is product-complete.
\end{proof}

Following \cite{Bennett-Tennenhaus2023}, an object $M\in \CT$ is called \textit{endoperfect} if, for every $X\in \CT^c$, the left $\End_\CT(M)$-module $\Hom_\CT(X,M)$ has DCC on cyclic submodules. Also, an object $M$ is called \textit{endonoetherian} if, for every $X\in\CT^c$, the $\End_\CT(M)$-module $\Hom_\CT(X,M)$ is Noetherian. We summarize here the relationships between these classes.

\begin{proposition}
	
	Let $M$ be an object in $\CT$. Consider the following statements:
	\begin{itemize}
		\item[(1)] $M$ is endofinite;
		\item[(2)] $M$ is product-complete;
		\item[(3)] $M$ is $\Sigma$-pure-injective;
		\item[(4)] $M$ is endoperfect.
	\end{itemize}
	Then $(1)\implies (2)\implies (3)\implies (4)$. If $M$ is endonoetherian, then $(4)\implies (1)$.
\end{proposition}

\begin{proof}
	If $M$ is endoperfect and endonoetherian, then, by \cite[Corollary 8.3]{Bennett-Tennenhaus2023}, $M$ is $\Sigma$-pure-injective. Furthermore, from Lemma \ref{Lemma:Endofinite}, it follows that $M$ is endofinite.
\end{proof}

\section*{Acknowledgements}

    The research of this paper is supported by a grant of the Ministry of Research, Innovation and Digitization, CNCS - UEFISCDI, project number PN-IV-P1-PCE-2023-0060, within PNCDI IV.


\begin{thebibliography}{99}
    \bibitem{Adamek&Rosicky1994}	J. Ad\'amek, J. Rosick\'y,
	\emph{Locally Presentable and Accessible Categories}, London Math. Soc., Lecture Note Ser., Vol. 189, Cambridge University Press, 1994.
	
	\bibitem{Angeleri2000}	L. Angeleri H\"{u}gel,
	\emph{On some precovers and preenvelopes}, Habilitationsschrift, 2000.

    \bibitem{Angeleri2002}  L. Angeleri H\"{u}gel,
    \emph{Direct summands of products}, Arch. Math. \textbf{78}(1) (2002), 12--23.

    \bibitem{Angeleri&Herbera2008}		L. Angeleri H\"{u}gel, D. Herbera,
	\emph{Mittag-Leffler conditions on modules}, Indiana Univ. Math. J. \textbf{57}(5) (2008), 2459--2517.
	
	\bibitem{Bennett-Tennenhaus2023}	R. Bennett-Tennenhaus,
	\emph{Characterisations of $\Sigma$-pure-injectivity in triangulated categories and applications to endoperfect objects}, Fund. Math. \textbf{261} (2023), No. 2, 133--155.
	
	\bibitem{Breaz&Rafiliu2025}		S. Breaz, C. Rafiliu,
	\emph{Comparing $\Add(M)$ with $\Prod(M)$}, J. Algebra \textbf{682} (2025), 804--823.

    \bibitem{Garkusha&Prest2005}    G. Garkusha, M. Prest,
    \emph{Triangulated categories and the Ziegler spectrum}, Algebr. Represent. Theory \textbf{8} (2005), No. 4, 499--523.
    
    \bibitem{Hazewinkel&Gubareni&Kirichenko2004}   M. Hazewinkel, N. Gubareni, V.V. Kirichenko,
    \emph{Algebras, Rings and Modules}, Vol. 1. Springer, 2004.

    \bibitem{Kostas&Psaroudakis&Vitoria2025}    P. Kostas, C. Psaroudakis, J. Vit\'oria,
    \emph{Intrinsic homological algebra for triangulated categories}, 	arXiv:2512.18417.
	
	\bibitem{Krause&Saorin1998}		H. Krause, M. Saor\'\i{}n,
	\emph{On minimal approximations of modules}, in: E.L. Green, B. Huisgen-Zimmermann (Eds.), Trends in the Representation Theory of Finite Dimensional Algebras, Contemp. Math. 229 (1998), 227--236.
	
	\bibitem{Krause2000}	H. Krause,
	\emph{Smashing subcategories and the telescope conjecture - an algebraic approach}, Invent. Math. \textbf{139} (2000), 99--133.

    \bibitem{Krause2022}	H. Krause,
	\emph{Homological Theory of Representations}, Cambridge University Press, 2022.

    \bibitem{Krause2023}    H. Krause,
    \emph{Completions of triangulated categories}, notes for a master class at Aarhus University (March 22--24, 2023), \url{https://arxiv.org/abs/2309.01260v1}.

    \bibitem{Krause&Reichenbach2001}    H. Krause, U. Reichenbach,
    \emph{Endofiniteness in stable homotopy theory}, Trans. Amer. Math. Soc. \textbf{353} (2001), No. 1, 157--173.
	
	\bibitem{Neeman2001}	A. Neeman,
	\emph{Triangulated categories}, Annals of Mathematics Studies, vol. 148, Princeton University Press, Princeton, 2001.

    \bibitem{Prest2009}	M. Prest,
	\emph{Purity, spectra and localisation}, Encyclopedia of Mathematics and its Applications, 121, Cambridge University Press, Cambridge, 2009.

    \bibitem{Prest&Wagstaffe2024}	M. Prest, R. Wagstaffe,
	\emph{Model theory in compactly generated (tensor-)triangulated categories}, Model Theory \textbf{3} (2024), 147--197.

    \bibitem{Zimmermann-Huisgen&Zimmermann1990}    B. Zimmermann-Huisgen, W. Zimmermann,
    \emph{On the sparsity of representations of rings of pure global dimension zero}, Trans. Amer. Math. Soc. \textbf{320} (1990), 695--711.
\end{thebibliography}
\end{document}